\documentclass[11pt]{amsart}

\usepackage[english]{babel}
\usepackage[T1]{fontenc}
\usepackage[utf8]{inputenc}
\usepackage{lmodern}
\usepackage{amsmath,amsfonts,amssymb,amsthm}
\usepackage{enumitem}
\usepackage{array,booktabs}
\usepackage[margin=2.5cm]{geometry}
\usepackage[hidelinks]{hyperref}

\newtheorem{theorem}{Theorem}[section]
\newtheorem{proposition}[theorem]{Proposition}
\newtheorem{lemma}[theorem]{Lemma}
\newtheorem{corollary}[theorem]{Corollary}
\newtheorem*{theoremA}{Theorem A}
\newtheorem*{theoremB}{Theorem B}
\theoremstyle{definition}
\newtheorem{example}[theorem]{Example}
\theoremstyle{remark}
\newtheorem{remark}[theorem]{Remark}

\DeclareMathOperator{\Der}{Der}
\DeclareMathOperator{\ad}{ad}
\DeclareMathOperator{\Aut}{Aut}
\DeclareMathOperator{\Hom}{Hom}
\DeclareMathOperator{\rank}{rank}
\DeclareMathOperator{\id}{id}
\DeclareMathOperator{\Span}{span}
\DeclareMathOperator{\diag}{diag}
\newcommand{\C}{\mathbb{C}}
\newcommand{\Z}{Z}
\newcommand{\g}{\mathfrak{g}}
\newcommand{\tor}{\mathfrak{t}}

\setlist[enumerate]{label=(\alph*),topsep=3pt,itemsep=1pt}
\allowdisplaybreaks[1]
\begin{document}

\title{On Lie algebras without outer derivations}

\author{Kobiljon Abdurasulov}
\address{CMA-UBI, University of Beira Interior, Rua Marqu\^es D'\'Avila e Bolama,
6201-001, Covilh\~a, Portugal; Institute of Mathematics, Academy of Sciences of Uzbekistan, Tashkent,
Uzbekistan}
\email{abdurasulov0505@mail.ru}


\begin{abstract}
Classical theorems assert that every derivation of a semisimple Lie algebra is inner, while every nonzero
nilpotent Lie algebra admits an outer derivation. In this paper, we study the question of which
finite-dimensional complex Lie algebras admit outer derivations. First, we revisit solvable Lie algebras whose
nilradical has maximal rank, and give a complete proof of the fact that such an algebra admits an outer
derivation as soon as the dimension of the complementary space to the nilradical is less than the rank.
Moreover, we show that maximal rank is not needed: a solvable Lie algebra $R$ with nilradical $N$ admits an
outer derivation whenever $\dim R/N<\rank N$. Second, we describe the space of outer derivations of the
semidirect product of a nilpotent Lie algebra $N$ with an arbitrary torus of $\Der N$. As a consequence, we
obtain a criterion for solvable Lie algebras: all derivations of $R$ are inner if and only if $R$ is the
semidirect product of $N$ with a maximal torus $T$ of $\Der N$ satisfying two explicit conditions on the centre
of $N$ and on the derivations of $N$ commuting with $T$. Third, for an arbitrary Lie algebra with Levi
decomposition $L=S\ltimes R$ we show that the space of outer derivations of $L$ is isomorphic to the space of
$S$-invariant derivations of the radical modulo the inner derivations by elements of $C_R(S)$.
\end{abstract}

\maketitle

\section{Introduction}

Derivations are one of the main tools in the structure theory of Lie algebras. For a Lie algebra $L$ the
inner derivations $\ad_a=[a,\cdot\,]$, $a\in L$, form an ideal $\ad L$ of the Lie algebra $\Der L$ of all
derivations, and the quotient $\Der L/\ad L$ is the first cohomology group $H^1(L,L)$ of $L$ with coefficients in
the adjoint module. A derivation which is not inner is called \emph{outer}. Two classical results describe the
opposite extremes. Every derivation of a semisimple Lie algebra over a field of characteristic zero is
inner~\cite{Jac62}. On the other hand, every nonzero nilpotent Lie algebra admits an outer
derivation~\cite{Jac55,Togo67}. This remains true even for characteristically nilpotent Lie algebras, all of whose
derivations are nilpotent. 

For solvable Lie algebras both situations occur, and the question becomes more delicate. Lie algebras
$L$ with trivial centre and $\Der L=\ad L$ are called \emph{complete}. Derivations and completeness were studied by
Jacobson~\cite{Jac55}, Leger~\cite{Leg63} and T\^og\^o~\cite{Togo67}, and the structure of solvable complete Lie
algebras was investigated by Meng and Zhu~\cite{Meng94,MZ96}; see also~\cite{AC03,Hsie05}. Solvable Lie algebras with a
given nilradical, and in particular their maximal solvable extensions, were considered in~\cite{AOR22}.
Non-solvable Lie algebras with only inner derivations were recently studied in~\cite{GOR26}.

In~\cite{AG20} we considered a complex solvable Lie algebra $R=N\oplus Q$ whose nilradical $N$ has maximal rank,
where $Q$ is a complementary subspace to $N$. The algebras with $\dim Q=\dim N/N^2$ were described in~\cite{KA18}, and
all their derivations are inner. The main result of~\cite{AG20} states that this is the only case without outer
derivations: if $\dim Q<\dim N/N^2$, then $R$ admits an outer derivation. However, the argument given there in the
case of trivial centre is not complete (see Remark~\ref{rem:old-proof}). One aim of the present paper is to give a
complete proof. The other aim is to consider the question in general: \emph{which Lie algebras admit outer
derivations?}

\medskip
\noindent\textbf{Main results.} Throughout, all Lie algebras are finite-dimensional over $\C$.
\begin{enumerate}
\item If $R$ is solvable with nilradical $N$ and $\dim R/N<\rank N$, then $R$ admits an outer derivation
  (Theorem~\ref{thm:rank}). For nilradicals of maximal rank this is the main theorem of~\cite{AG20}
  (Corollary~\ref{cor:old}).
\item If $N$ is nilpotent, $T$ is a torus of $\Der N$ and $R=T\ltimes N$, then
  \[\Der R/\ad R\;\cong\;\Der(N)^T/\bigl(T+\ad_N(N^T)\bigr)\;\oplus\;\Hom\bigl(T,\Z(N)\cap N^T\bigr)\]
  (Theorem~\ref{thm:formula}).
\item A nonzero solvable Lie algebra $R$ has no outer derivations if and only if
  $R\cong T\ltimes N$, where $N$ is nilpotent, $T$ is a maximal torus of $\Der N$, the centre of $N$ contains
  no nonzero $T$-invariant vector, and every derivation of $N$ commuting with $T$ is the sum of an element of
  $T$ and an inner derivation by a $T$-invariant element (Theorem~A).
\item If $L=S\ltimes R$ is a Levi decomposition, then
  \[\Der L/\ad L\;\cong\;\Der(R)^S/\ad_R(C_R(S))\]
  (Theorem~B).
\end{enumerate}

The paper is organized as follows. In Section~2 we recall the necessary facts. In Section~3 we show that a
solvable Lie algebra with nonzero centre admits an outer derivation. Section~4 is devoted to solvable Lie
algebras; it contains Theorem~A and examples. In Section~5 we consider arbitrary Lie algebras and prove
Theorem~B.

\section{Preliminaries}

We fix notation and recall the definitions and the classical facts that will be used in this paper. All
vector spaces are over the field $\C$ of complex numbers; the arguments only use that the field is algebraically
closed of characteristic zero.

For a Lie algebra $L$ and a subset $X\subseteq L$ we denote by $C_L(X)=\{x\in L:\ [x,X]=0\}$ the centralizer of
$X$ and by $\Z(L)=C_L(L)$ the centre. The lower central series is $L^1=L$, $L^{k+1}=[L^k,L]$; in particular,
$L^2=[L,L]$ is the derived algebra. The largest nilpotent ideal of $L$ is the \emph{nilradical} $N(L)$, and the
largest solvable ideal is the \emph{radical} $R(L)$.

A linear map $D\colon L\to L$ is a \emph{derivation} if $D([x,y])=[D(x),y]+[x,D(y)]$ for all $x,y\in L$. For an
ideal $I$ of $L$ and $X\subseteq L$ we write $\ad_I(X)=\{\ad_x|_I:\ x\in X\}$.

A \emph{torus} of a Lie algebra $\g\subseteq\mathfrak{gl}(V)$ is an abelian subalgebra consisting of
semisimple (that is, diagonalizable) operators. It is \emph{maximal} if it is not properly contained in another
torus of $\g$. If $T$ is a torus acting on a space $V$, then $V=\bigoplus_{\alpha\in T^*}V_\alpha$, where
$V_\alpha=\{v:\ t(v)=\alpha(t)v$ for all $t\in T\}$, and we write $V^T=V_0$. We denote by $\Der(N)^T$ the space of
derivations of $N$ commuting with $T$.

For a nilpotent Lie algebra $N$, its \emph{rank} $\rank N$ is the dimension of a maximal torus of $\Der N$; it is
well defined by (F3) below. The algebra $N$ has \emph{maximal rank} if $\rank N=\dim N/N^2$, the number of
generators of $N$. For a torus $T\subseteq\Der N$, the semidirect product $T\ltimes N$ is the space $T\oplus N$ with
the brackets $[t,n]=t(n)$, $[t,t']=0$ and the bracket of $N$ on $N$.

We shall use the following classical facts.
\begin{enumerate}[label=(F\arabic*),leftmargin=2.5em]
\item The semisimple and nilpotent parts of a derivation are derivations~\cite[\S4.2]{Hum72}. Moreover, $\Der L$
  is the Lie algebra of the algebraic group $\Aut L$; in particular, it is an algebraic Lie algebra~\cite{Bor91}.
\item Let $\g$ be a solvable algebraic Lie algebra of operators and $\tor$ a maximal torus of $\g$. Then the
  nilpotent elements of $\g$ form an ideal $\g_n$, and $\g=\tor\oplus\g_n$~\cite{Bor91}.
\item Maximal tori of an algebraic Lie algebra are conjugate under its algebraic group; in particular, they have
  the same dimension~\cite{Bor91}.
\item $D(R(L))\subseteq N(L)$ for every $D\in\Der L$. In particular, $[L,R(L)]\subseteq N(L)$, and
  $R^2\subseteq N$ for a solvable Lie algebra $R$ with nilradical $N$~\cite{Jac62}.
\item Every nonzero nilpotent Lie algebra admits an outer derivation~\cite{Jac55,Togo67}.
\end{enumerate}

We also need four elementary lemmas. Although these lemmas can also be found in other papers, we include them here because their proofs are short and they are used in our work.

\begin{lemma}\label{lem:centralizer}
Let $R$ be a solvable Lie algebra with nilradical $N$. Then $C_R(N)\subseteq N$.
\end{lemma}
\begin{proof}
The centralizer $C=C_R(N)$ is an ideal of $R$. By (F4) we have $[C,C]\subseteq R^2\subseteq N$, hence
$[C,[C,C]]\subseteq[C,N]=0$. Thus $C$ is a nilpotent ideal, and $C\subseteq N$.
\end{proof}

\begin{lemma}\label{lem:comm}
Let $D\in\Der L$ and $h\in L$. Then $[D,\ad_h]=\ad_{D(h)}$. In particular, $D$ commutes with $\ad_h$ if and only if
$D(h)\in\Z(L)$.
\end{lemma}
\begin{proof}
By the Leibniz rule, $D([h,x])-[h,D(x)]=[D(h),x]$ for all $x\in L$.
\end{proof}

\begin{lemma}\label{lem:weight}
Let $\tor\subseteq\Der L$ be a torus consisting of inner derivations, and let $\Der(L)^{\tor}$ be the space of
derivations commuting with $\tor$. Then $\Der L=\ad L+\Der(L)^{\tor}$.
\end{lemma}
\begin{proof}
For $s\in\tor$ the operator $D\mapsto[s,D]$ is diagonalizable on $\mathfrak{gl}(L)$, because $s$ is
diagonalizable on $L$. It preserves $\Der L$, and these operators commute for different $s$. Hence
$\Der L=\bigoplus_{\lambda\in\tor^*}\Der(L)_\lambda$ with $\Der(L)_0=\Der(L)^{\tor}$. Let
$D\in\Der(L)_\lambda$ with $\lambda\neq0$, and choose $s=\ad_h\in\tor$ with $\lambda(s)\neq0$. Then
$\lambda(s)D=[\ad_h,D]=-\ad_{D(h)}$ by Lemma~\ref{lem:comm}, so $D$ is inner.
\end{proof}

\begin{lemma}\label{lem:central}
Let $f\colon L\to\C$ be a linear form with $f(L^2)=0$, and let $z\in\Z(L)$. Then $D_{f,z}(x)=f(x)z$ is a
derivation of $L$. Every inner derivation of $L$ vanishes on $\Z(L)$.
\end{lemma}
\begin{proof}
We have $D_{f,z}([x,y])=0$ and $[f(x)z,y]+[x,f(y)z]=0$, since $z$ is central. The second statement is obvious.
\end{proof}

\section{Solvable Lie algebras with nonzero centre}

In this section we prove that a solvable Lie algebra without outer derivations has trivial centre. We start with
a simple observation, which holds for arbitrary Lie algebras.

\begin{proposition}\label{prop:center}
If $\Z(L)\not\subseteq L^2$, then $L$ admits an outer derivation.
\end{proposition}
\begin{proof}
Let $z\in\Z(L)\setminus L^2$, and let $f$ be a linear form with $f(L^2)=0$ and $f(z)=1$. By
Lemma~\ref{lem:central}, $D_{f,z}$ is a derivation with $D_{f,z}(z)=z\neq0$, while inner derivations vanish on
$\Z(L)$. Hence $D_{f,z}$ is outer.
\end{proof}

\begin{theorem}\label{thm:center}
Let $R$ be a solvable Lie algebra with $\Z(R)\neq0$. Then $R$ admits an outer derivation.
\end{theorem}
\begin{proof}
If $R$ is nilpotent, the statement is (F5). Let $R$ be non-nilpotent with nilradical $N$, and suppose that
$\Der R=\ad R$. Then $\g=\Der R=\ad R\cong R/\Z(R)$ is solvable, and it is algebraic by (F1). Fix a maximal torus
$\tor$ of $\g$; by (F2), $\g=\tor\oplus\g_n$.

First, we show that $\ad^{-1}(\g_n)=N$. The preimage $I=\ad^{-1}(\g_n)$ is an ideal consisting of
$\ad$-nilpotent elements, so it is nilpotent by Engel's theorem, and $I\subseteq N$. Conversely, for $n\in N$
we have $\ad_n(R)\subseteq N$ and $\ad_n(N^i)\subseteq N^{i+1}$, so $\ad_n$ is nilpotent. Hence $I=N$.

Since $R\neq N$, we have $\tor\neq0$, and there is $h\in R\setminus N$ with $\ad_h\in\tor$. Choose a linear form
$f$ with $f(N)=0$ and $f(h)=1$. Then $f(R^2)=0$ by (F4). Fix $0\neq z\in\Z(R)$. By Lemma~\ref{lem:central},
$D=D_{f,z}$ is a derivation. As $z\in\Z(R)\subseteq N$, we have $f(z)=0$, so $D^2=0$ and $D\in\g_n$. Therefore
$D=\ad_a$ for some $a\in N$.

Since $\tor$ acts diagonalizably on $R$, write $a=\sum_\alpha a_\alpha$ with $a_\alpha\in R_\alpha$. Then
$\ad_h(a)=\sum_\alpha\alpha(\ad_h)a_\alpha$ has zero component in $R_0$. On the other hand,
$\ad_h(a)=-[a,h]=-D(h)=-z$, and $z\neq0$ lies in $R_0$ because it is central. This is a contradiction.
\end{proof}

\begin{remark}
Theorem~\ref{thm:center} is the solvable case of a result of Leger~\cite{Leg63}, which was used
in~\cite[Proposition~1]{AG20}; we have included a direct proof. For non-solvable Lie algebras the statement is no
longer true: there exist Lie algebras with nonzero centre and only inner derivations, see~\cite{GOR26} and the
references given there.
\end{remark}

\section{Solvable Lie algebras without outer derivations}

\subsection{The structure of solvable Lie algebras without outer derivations}
We begin with the following extension lemma.

\begin{lemma}\label{lem:ext}
Let $L=H\oplus N$ as vector spaces, where $N$ is an ideal and $[H,H]=0$. Let $d\in\Der N$ commute with
$\ad_h|_N$ for all $h\in H$. Then the map $D$ defined by $D|_N=d$ and $D|_H=0$ is a derivation of $L$ which
commutes with $\ad_h$ for all $h\in H$.
\end{lemma}
\begin{proof}
The Leibniz rule holds on $N\times N$ because $d\in\Der N$, on $H\times H$ because $[H,H]=0$, and on $H\times N$
because $d([h,n])=[h,d(n)]$. The last claim follows from Lemma~\ref{lem:comm}, since $D(h)=0$.
\end{proof}

\begin{proposition}\label{prop:structure}
Let $R$ be a nonzero solvable Lie algebra with nilradical $N$ and $\Der R=\ad R$. Then
\begin{enumerate}
\item $\Z(R)=0$, and $R$ is not nilpotent;
\item for a maximal torus $\tor$ of $\Der R$, the space $\widetilde\tor=\ad^{-1}(\tor)$ is an abelian
  subalgebra, and $R=\widetilde\tor\oplus N$;
\item the map $\rho\colon\widetilde\tor\to\Der N$, $\rho(h)=\ad_h|_N$, is injective, and $T=\rho(\widetilde\tor)$
  is a maximal torus of $\Der N$. Consequently, $R\cong T\ltimes N$ and $\dim R/N=\rank N$.
\end{enumerate}
\end{proposition}
\begin{proof}
(a) follows from (F5) and Theorem~\ref{thm:center}.

(b) Since $\Z(R)=0$, the map $\ad$ is injective, so $\widetilde\tor\cong\tor$ is abelian. As in the proof of
Theorem~\ref{thm:center}, $\Der R=\tor\oplus\g_n$ and $\ad^{-1}(\g_n)=N$; hence $R=\widetilde\tor\oplus N$.

(c) If $\rho(h)=0$, then $h\in C_R(N)\subseteq N$ by Lemma~\ref{lem:centralizer}, and
$h\in\widetilde\tor\cap N=0$. The elements of $T$ are pairwise commuting semisimple derivations of $N$, so $T$ is a
torus. Suppose that $T\subsetneq T_1$ for a torus $T_1$ of $\Der N$, and let $d\in T_1\setminus T$. By
Lemma~\ref{lem:ext}, the map $D$ with $D|_N=d$ and $D|_{\widetilde\tor}=0$ is a derivation of $R$ commuting with
$\tor$. It is semisimple, so $\tor+\C D$ is a torus of $\Der R$, and $D\in\tor$ by maximality. Then $D=\ad_{h_0}$
with $h_0\in\widetilde\tor$, and $d=D|_N=\rho(h_0)\in T$, a contradiction. Thus $T$ is a maximal torus. The bracket
$[h,n]=\rho(h)(n)$ identifies $R$ with $T\ltimes N$, and $\dim R/N=\dim T=\rank N$ by (F3).
\end{proof}

\begin{theorem}\label{thm:rank}
Let $R$ be a solvable Lie algebra with nilradical $N$. If $\dim R/N<\rank N$, then $R$ admits an outer
derivation.
\end{theorem}
\begin{proof}
The condition implies $R\neq0$. If all derivations of $R$ were inner, Proposition~\ref{prop:structure}(c) would
give $\dim R/N=\rank N$.
\end{proof}

\begin{corollary}[{\cite[Theorem~2]{AG20}}]\label{cor:old}
Let $R=N\oplus Q$ be a solvable Lie algebra whose nilradical $N$ has maximal rank. If $\dim Q<\dim N/N^2$, then
$R$ admits an outer derivation.
\end{corollary}
\begin{proof}
We have $\dim R/N=\dim Q<\dim N/N^2=\rank N$, and Theorem~\ref{thm:rank} applies.
\end{proof}

\begin{remark}[On the proof in~{\cite{AG20}}]\label{rem:old-proof}
In~\cite{AG20} the case $\Z(R)=0$ was treated by writing the operators $\ad_{x_i}$, where $x_1,\dots,x_s$ is a basis
of $Q$, in triangular form and separating their diagonal parts. In general the diagonal part of a triangular
derivation is not a derivation, and one has to use the Jordan decomposition instead. Furthermore, the
semisimple parts obtained in this way need not commute for an arbitrary choice of $Q$, and the argument
in~\cite{AG20} shows only that the brackets $[x_i',x_j']$ of the modified elements lie in $C_R(N)$, which does not
imply that they lie in $\Z(R)$. These difficulties disappear if, as in Proposition~\ref{prop:structure}, the
complementary space is chosen as the preimage of a maximal torus of $\Der R$. Thus the statement
of~\cite[Theorem~2]{AG20} is correct, and Corollary~\ref{cor:old} gives a complete proof of it.
\end{remark}

\subsection{Outer derivations of \texorpdfstring{$T\ltimes N$}{T x N}}
By Proposition~\ref{prop:structure}, it remains to study the algebras $T\ltimes N$. The next theorem describes
their outer derivations; here the torus $T$ is not assumed to be maximal.

\begin{theorem}\label{thm:formula}
Let $N$ be a nilpotent Lie algebra, $T$ a torus of $\Der N$, $R=T\ltimes N$ and $Z_0=\Z(N)\cap N^T$. Then $N$ is the
nilradical of $R$, $\Z(R)=Z_0$, and
\[
\Der R/\ad R\;\cong\;\Der(N)^T/\bigl(T+\ad_N(N^T)\bigr)\;\oplus\;\Hom(T,Z_0).
\]
In particular,
\begin{equation}\label{eq:dim}
\dim\Der R/\ad R=\dim\Der(N)^T-\dim\bigl(T+\ad_N(N^T)\bigr)+\dim T\cdot\dim Z_0 .
\end{equation}
\end{theorem}
\begin{proof}
\emph{Step 1: the nilradical.} Let $x=t+n$, $t\in T$, $n\in N$, be an $\ad$-nilpotent element of $R$. By Lie's
theorem, the solvable Lie algebra $T+\ad_N(N)\subseteq\Der N$ can be written in triangular form. Since $\ad_n|_N$ is
nilpotent, the diagonal of $\ad_x|_N=t+\ad_n|_N$ coincides with that of $t$. Hence all eigenvalues of $t$ vanish, and
$t=0$ since $t$ is semisimple. Therefore the nilradical, which consists of $\ad$-nilpotent elements, is contained
in $N$, and so it is equal to $N$.

\emph{Step 2: the centre.} Clearly, $Z_0\subseteq\Z(R)$. Let $z=t+n$ be central. Then $[T,z]=0$ gives $n\in N^T$,
and $[z,N]=0$ gives $t=-\ad_n|_N$. This operator is both semisimple and nilpotent, so it is zero. Hence
$z=n\in\Z(N)\cap N^T=Z_0$.

\emph{Step 3: derivations commuting with $\ad T$.} Let $\Der(R)^T$ be the space of derivations of $R$ commuting
with $\ad T$. If $D\in\Der(R)^T$, then $D(T)\subseteq\Z(R)=Z_0$ by Lemma~\ref{lem:comm}, and $D(N)\subseteq N$ by (F4).
Thus $D$ determines a pair
\[
(d,\psi)=(D|_N,D|_T)\in\Der(N)^T\oplus\Hom(T,Z_0).
\]
Conversely, for each such pair the map $D(t+n)=\psi(t)+d(n)$ is a derivation of $R$. Indeed, the Leibniz rule holds
on $N\times N$ since $d\in\Der N$; on $T\times T$ since $[\psi(t),t']+[t,\psi(t')]=0$; and on $T\times N$ since
$[\psi(t),n]=0$ and $d(t(n))=t(d(n))$. Since $D(T)\subseteq\Z(R)$, it commutes with $\ad T$ by Lemma~\ref{lem:comm}.
Hence $\Der(R)^T\cong\Der(N)^T\oplus\Hom(T,Z_0)$.

\emph{Step 4: inner derivations.} Let $y=t+m$, $t\in T$, $m\in N$, and suppose that $\ad_y$ commutes with $\ad T$. By
Lemma~\ref{lem:comm}, $h(m)=[h,y]\in\Z(R)=Z_0\subseteq N^T$ for every $h\in T$. But the component of $h(m)$ of weight
zero is zero, so $h(m)=0$, that is, $m\in N^T$. In this case $\ad_y$ vanishes on $T$, and it corresponds to the
pair $(t+\ad_m|_N,0)$. Conversely, for $t\in T$ and $m\in N^T$ the derivation $\ad_{t+m}$ commutes with $\ad T$.
Thus the inner derivations in $\Der(R)^T$ correspond to the subspace $\bigl(T+\ad_N(N^T)\bigr)\oplus0$.

Since $\ad T$ is a torus consisting of inner derivations, Lemma~\ref{lem:weight} gives $\Der R=\ad R+\Der(R)^T$.
Therefore $\Der R/\ad R\cong\Der(R)^T/(\ad R\cap\Der(R)^T)$, and the theorem follows from Steps~3 and~4.
\end{proof}

\begin{theoremA}
Let $R$ be a nonzero solvable Lie algebra. Then $\Der R=\ad R$ if and only if $R\cong T\ltimes N$, where $N$ is
a nilpotent Lie algebra and $T$ is a maximal torus of $\Der N$ such that
\begin{enumerate}[label=\textup{(C\arabic*)}]
\item $\Z(N)\cap N^T=0$;
\item every derivation $d$ of $N$ commuting with $T$ has the form $d=t+\ad_m|_N$ with $t\in T$ and $m\in N^T$.
\end{enumerate}
In this case $N$ is the nilradical of $R$, $\Z(R)=0$ and $\dim R/N=\rank N$.
\end{theoremA}
\begin{proof}
If $R\cong T\ltimes N$ and (C1), (C2) hold, then both summands in Theorem~\ref{thm:formula} vanish, and
$\Der R=\ad R$. Conversely, let $\Der R=\ad R$. By Proposition~\ref{prop:structure}, $R\cong T\ltimes N$ with a
maximal torus $T$ of $\Der N$, and $T\neq0$ since $R$ is not nilpotent. By Theorem~\ref{thm:formula},
$\Hom(T,\Z(N)\cap N^T)=0$ and $\Der(N)^T=T+\ad_N(N^T)$. The first equality gives (C1), because $T\neq0$, and the
second one is (C2). The last statement follows from Theorem~\ref{thm:formula} and (F3).
\end{proof}

\begin{remark}
Condition (C2) already implies that the torus $T$ is maximal. Indeed, let $T\subseteq T_1$ for a torus $T_1$ of
$\Der N$, and let $d\in T_1$. Then $d$ commutes with $T$, so $d-t=\ad_m|_N$ for some $t\in T$ and $m\in N^T$. The left-hand
side is semisimple and the right-hand side is nilpotent. Hence $d=t\in T$.
\end{remark}

\subsection{Nilradicals of maximal rank}
We now show that for nilradicals of maximal rank conditions (C1) and (C2) are satisfied automatically.

\begin{lemma}\label{lem:rank-bound}
For every nilpotent Lie algebra $N$ we have $\rank N\le\dim N/N^2$.
\end{lemma}
\begin{proof}
Let $T$ be a maximal torus of $\Der N$, and let $V$ be a $T$-invariant complement to $N^2$; it generates $N$. If
$t\in T$ vanishes on $V$, then $t=0$. Therefore $T$ is isomorphic to a space of commuting diagonalizable operators
on $V$, and $\dim T\le\dim V=\dim N/N^2$.
\end{proof}

\begin{corollary}\label{cor:KA}
Let $N$ be a nonzero nilpotent Lie algebra of maximal rank and $T$ a maximal torus of $\Der N$. Then $T\ltimes N$ has no
outer derivations. In particular, all derivations of the algebras of~\cite{KA18} with $\dim Q=\dim N/N^2$ are inner.
\end{corollary}
\begin{proof}
Let $e_1,\dots,e_k$, $k=\dim N/N^2$, be generators of $N$ which are weight vectors of $T$, and let
$\varepsilon_1,\dots,\varepsilon_k$ be their weights. If $\varepsilon_j(t)=0$ for all $j$, then $t$ vanishes on the
generators, and $t=0$. Hence the weights $\varepsilon_j$ span $T^*$, and since $\dim T=k$, they form a basis of
$T^*$. The space $N^2$ is spanned by brackets of at least two generators, so its weights have the form
$\sum_j\alpha_j\varepsilon_j$, where $\alpha_j$ are nonnegative integers with $\sum_j\alpha_j\ge2$. It follows that
zero is not a weight of $N$ and that the weight space of $\varepsilon_j$ is $\C e_j$. The first statement gives
$N^T=0$, so (C1) holds. If a derivation $d$ commutes with $T$, then it preserves the weight spaces, so
$d(e_j)=c_je_j$. The element $t\in T$ with $\varepsilon_j(t)=c_j$ for all $j$ coincides with $d$ on the generators, so
$d=t$, and (C2) holds. It remains to apply Theorem~A.

In the basis of~\cite[Theorem~1]{KA18}, the space $\Span\{x_1,\dots,x_k\}$ is an abelian subalgebra acting on $N$ by a
$k$-dimensional torus. This torus is maximal by Lemma~\ref{lem:rank-bound}, which proves the second statement.
\end{proof}

\begin{remark}
The decomposition of solvable complete Lie algebras into the sum of a torus and the nilradical, and the first
statement of Corollary~\ref{cor:KA}, are due to Meng and Zhu~\cite{Meng94,MZ96}; see also~\cite{AC03}. We have given
proofs in order to make the paper self-contained.
\end{remark}

\subsection{Examples}
The following example shows that maximal rank of the nilradical is not necessary for the absence of outer
derivations.

\begin{example}\label{ex:N5}
Let $N_5$ be the nilpotent Lie algebra with basis $e_1,\dots,e_5$ and nonzero brackets
\begin{equation}\label{eq:N5}
[e_1,e_2]=e_3,\quad[e_1,e_3]=e_4,\quad[e_1,e_4]=e_5,\quad[e_2,e_3]=e_5.
\end{equation}
The map $t_0=\diag(1,2,3,4,5)$ is a derivation of $N_5$, since $[e_i,e_j]\in\C e_{i+j}$. Let $d$ be a
derivation commuting with $t_0$. As the eigenvalues of $t_0$ are distinct, $d$ is diagonal in the basis
$e_1,\dots,e_5$. Let $d(e_1)=ae_1$ and $d(e_2)=be_2$. Then $d(e_3)=(a+b)e_3$ and $d(e_4)=(2a+b)e_4$, and the last two
brackets in~\eqref{eq:N5} give
\[
d(e_5)=(3a+b)e_5=(a+2b)e_5 .
\]
Hence $b=2a$ and $d=at_0$. Thus $\Der(N_5)^{T}=T$ for $T=\C t_0$. In particular, $T$ is a maximal torus, and
$\rank N_5=1<2=\dim N_5/N_5^2$. Since $N_5^T=0$, conditions (C1) and (C2) are satisfied, and by Theorem~A all
derivations of the six-dimensional algebra $T\ltimes N_5$ are inner.
\end{example}

\begin{example}\label{ex:table}
We apply formula~\eqref{eq:dim} to some nilradicals of small dimension. Let
\begin{itemize}[leftmargin=1.5em]
\item $\mathfrak h_3$ be the Heisenberg algebra: $[e_1,e_2]=e_3$;
\item $\mathfrak n_4$ be the filiform algebra: $[e_1,e_2]=e_3$, $[e_1,e_3]=e_4$;
\item $\mathfrak f_{3,2}$ be the free $2$-step nilpotent algebra with generators $e_1,e_2,e_3$:
  $[e_1,e_2]=e_4$, $[e_1,e_3]=e_5$, $[e_2,e_3]=e_6$.
\end{itemize}
All of them, as well as the abelian algebras $\C^2$ and $\C^3$, have maximal rank. The results are collected in
Table~\ref{tab:examples}, where $a$ and $b$ are arbitrary complex parameters, so that the torus in the
corresponding row is two-dimensional.

\begin{table}[ht]
\caption{Outer derivations of $R=T\ltimes N$, where $Z_0=\Z(N)\cap N^T$.}\label{tab:examples}
\renewcommand{\arraystretch}{1.15}
\begin{tabular}{@{}llcccc@{}}
\toprule
$N$ & $T$ & $\dim\Der(N)^T$ & $\dim(T+\ad_N(N^T))$ & $\dim Z_0$ & $\dim\Der R/\ad R$\\
\midrule
$\mathfrak h_3$ & $\C\diag(1,1,2)$ & 4 & 1 & 0 & 3\\
$\mathfrak h_3$ & $\C\diag(1,0,1)$ & 3 & 2 & 0 & 1\\
$\mathfrak h_3$ & $\C\diag(1,2,3)$ & 2 & 1 & 0 & 1\\
$\mathfrak n_4$ & $\C\diag(1,1,2,3)$ & 3 & 1 & 0 & 2\\
$\C^2$ & $\C\diag(1,0)$ & 2 & 1 & 1 & 2\\
$\C^3$ & $\diag(a,b,0)$ & 3 & 2 & 1 & 3\\
$\mathfrak f_{3,2}$ & $\diag(a,b,0,a+b,a,b)$ & 5 & 3 & 0 & 2\\
\bottomrule
\end{tabular}
\end{table}

Let us explain some of the rows. For $N=\mathfrak h_3$ and $T=\C\diag(1,1,2)$, a derivation commuting with $T$ acts on
$\Span\{e_1,e_2\}$ by an arbitrary matrix $A$ and multiplies $e_3$ by the trace of $A$. Hence $\Der(N)^T\cong\mathfrak{gl}_2$,
and $N^T=0$. For $T=\C\diag(1,0,1)$, the derivations commuting with $T$ have the form
\[
e_1\mapsto\alpha e_1+\gamma e_3,\quad e_2\mapsto\beta e_2,\quad e_3\mapsto(\alpha+\beta)e_3 .
\]
Here $N^T=\C e_2$, and $\ad_{e_2}$ maps $e_1$ to $-e_3$, so $\dim(T+\ad_N(N^T))=2$.

For $N=\mathfrak f_{3,2}$ the space $N^T$ is spanned by $e_3$, and the derivations commuting with $T$ are determined by
\[
e_1\mapsto\alpha e_1+\lambda e_5,\quad e_2\mapsto\beta e_2+\mu e_6,\quad e_3\mapsto\gamma e_3 .
\]
Hence $\dim\Der(N)^T=5$. The derivation $\ad_{e_3}$ corresponds to $\alpha=\beta=\gamma=0$, $\lambda=\mu=-1$, so
$\dim(T+\ad_N(N^T))=3$. The other rows are obtained in the same way.

In all rows $\dim T<\dim N/N^2$, and the table agrees with Corollary~\ref{cor:old}. If $T$ is a maximal
torus of one of these algebras, then $T\ltimes N$ has no outer derivations by Corollary~\ref{cor:KA}.
\end{example}

\section{Arbitrary Lie algebras}

Now let $L=S\ltimes R$ be a Levi decomposition, where $S$ is semisimple and $R=R(L)$. We set
\[
\Der(R)^S=\{d\in\Der R:\ d([s,r])=[s,d(r)]\ \text{ for all } s\in S,\ r\in R\}.
\]
If $c\in C_R(S)$, then $\ad_c$ commutes with $\ad S$, so $\ad_R(C_R(S))\subseteq\Der(R)^S$.

\begin{lemma}\label{lem:levi}
Let $\Der(L)^S$ be the space of derivations of $L$ commuting with $\ad S$.
\begin{enumerate}
\item $\Der L=\ad L+\Der(L)^S$.
\item If $D\in\Der(L)^S$, then $D(S)=0$ and $D(R)\subseteq R$.
\end{enumerate}
\end{lemma}
\begin{proof}
(a) The algebra $S$ acts on $\Der L$ by $s\cdot D=[\ad_s,D]=-\ad_{D(s)}$ (Lemma~\ref{lem:comm}), so
$S\cdot\Der L\subseteq\ad L$. By Weyl's theorem, $\Der L=\Der(L)^S\oplus S\cdot\Der L$.

(b) By Lemma~\ref{lem:comm}, $D(S)\subseteq\Z(L)$. Then $D([s,s'])=[D(s),s']+[s,D(s')]=0$ for all $s,s'\in S$. Since
$S=[S,S]$, we obtain $D(S)=0$. Finally, $D(R)\subseteq N(L)\subseteq R$ by (F4).
\end{proof}

\begin{theoremB}
Let $L=S\ltimes R$ be a Levi decomposition. Then the restriction $D\mapsto D|_R$ induces an isomorphism
\[
\Der L/\ad L\;\cong\;\Der(R)^S/\ad_R\bigl(C_R(S)\bigr).
\]
In particular, $L$ has no outer derivations if and only if $\Der(R)^S=\ad_R(C_R(S))$.
\end{theoremB}
\begin{proof}
By Lemma~\ref{lem:levi}(b), the restriction map $\Der(L)^S\to\Der(R)^S$ is well defined and injective. Let us show
that it is surjective. For $d\in\Der(R)^S$ define $D$ by $D|_S=0$ and $D|_R=d$. The Leibniz rule holds on
$S\times S$ trivially, on $S\times R$ because $d([s,r])=[s,d(r)]$, and on $R\times R$ because $d\in\Der R$. Hence
$D\in\Der L$, and $D$ commutes with $\ad S$ by Lemma~\ref{lem:comm}, since $D(S)=0$.

Next, we determine the inner derivations in $\Der(L)^S$. The map $\ad\colon L\to\ad L$ is a surjective homomorphism of
$S$-modules, so by complete reducibility every $S$-invariant element of $\ad L$ has the form $\ad_c$ with
$c\in C_L(S)$. Moreover, $C_L(S)=C_R(S)$: if $c=s+r$ commutes with $S$, then $s\in\Z(S)=0$. Conversely, if
$c\in C_R(S)$, then $\ad_c\in\Der(L)^S$. Thus the restriction map sends $\ad L\cap\Der(L)^S$ onto $\ad_R(C_R(S))$.
Together with Lemma~\ref{lem:levi}(a) we obtain
\[
\Der L/\ad L\cong\Der(L)^S/\bigl(\ad L\cap\Der(L)^S\bigr)\cong\Der(R)^S/\ad_R(C_R(S)).\qedhere
\]
\end{proof}

\begin{remark}
By complete reducibility, an $S$-invariant derivation of $R$ which is inner is of the form $\ad_c|_R$ with
$c\in C_R(S)$. Therefore the last statement of Theorem~B can be formulated as follows: $L$ has no outer derivations if
and only if every derivation of $R$ commuting with $\ad_R(S)$ is inner. In this form the criterion is known, see
\cite[Theorem~2.4]{GOR26}.
\end{remark}

\begin{corollary}\label{cor:general}
Let $L=S\ltimes R$ be a Levi decomposition.
\begin{enumerate}
\item If $L$ is semisimple, then $L$ has no outer derivations.
\item If the radical $R$ is abelian and nonzero, then $L$ admits an outer derivation.
\item If $[S,R]=0$, then $L$ has no outer derivations if and only if $R$ has none.
\end{enumerate}
\end{corollary}
\begin{proof}
(a) Here $R=0$. (b) The identity map $\id_R$ belongs to $\Der(R)^S$, while $\ad_R(C_R(S))=0$. (c) In this case
$\Der(R)^S=\Der R$ and $C_R(S)=R$.
\end{proof}

\begin{example}
By Corollary~\ref{cor:general}(b), the algebra $\mathfrak{sl}_2\ltimes\C^2$ with the natural module $\C^2$ admits an
outer derivation. More precisely, $\Der(\C^2)^{\mathfrak{sl}_2}=\C\id$ by Schur's lemma, so the space of outer
derivations is one-dimensional.

Consider now $\mathfrak{gl}_2\ltimes\C^2=\mathfrak{sl}_2\ltimes R$, where $R=\C c\ltimes\C^2$ and $c$ acts as the
identity on $\C^2$. Let $d\in\Der(R)^{\mathfrak{sl}_2}$. Since $\C c$ and $\C^2$ are non-isomorphic simple
$\mathfrak{sl}_2$-modules, we have $d(c)=\beta c$ and $d(v)=\alpha v$ for $v\in\C^2$. Applying $d$ to $[c,v]=v$, we get
$\beta=0$. Hence $d=\ad_{\alpha c}|_R$ with $c\in C_R(\mathfrak{sl}_2)$, and all derivations of
$\mathfrak{gl}_2\ltimes\C^2$ are inner.
\end{example}

The results of this paper can be summarized as follows.

\begin{corollary}\label{cor:summary}
Let $L$ be a nonzero finite-dimensional complex Lie algebra with Levi decomposition $L=S\ltimes R$ and nilradical
$N$.
\begin{enumerate}
\item $L$ admits an outer derivation if and only if $\Der(R)^S\neq\ad_R(C_R(S))$.
\item If $L$ is solvable, then $L$ admits an outer derivation if and only if $L$ is not isomorphic to an algebra
  $T\ltimes N$ with $T$ a maximal torus of $\Der N$ satisfying \textup{(C1)} and \textup{(C2)}.
\item $L$ admits an outer derivation in each of the following cases:
  \begin{itemize}[leftmargin=1.5em]
  \item $\Z(L)\not\subseteq L^2$;
  \item $R$ is abelian and nonzero;
  \item $L$ is nilpotent;
  \item $L$ is solvable and $\Z(L)\neq0$;
  \item $L$ is solvable and $\dim L/N<\rank N$.
  \end{itemize}
\item $L$ has no outer derivations if $L$ is semisimple, or if $L=T\ltimes N$ with $N$ of maximal rank and $T$
  a maximal torus of $\Der N$.
\end{enumerate}
\end{corollary}


\end{document}